\documentclass[final,3p,times,fleqn]{elsarticle}

\usepackage[numbers]{natbib}

\usepackage{amsmath}
\usepackage{amssymb}
\usepackage{xcolor}
\newcommand{\blue}[1]{#1}

\newcommand{\cv}[1]{\begin{pmatrix} #1 \end{pmatrix}}

\newcommand{\ub}[1]{\overline{#1}}

\newcommand{\bp}{\ub{p}}
\newcommand{\bg}{\ub{g}}
\newcommand{\dup}[2]{\left\langle#1,#2\right\rangle}
\newcommand{\wf}{\check f}

\newcommand{\fold}{f_\mathrm{pt}}
\newcommand{\rF}{\|r_F\|_\infty}

\DeclareMathOperator{\dinf}{d_\infty}
\DeclareMathOperator{\act}{\mathrm{act}}

\DeclareMathOperator{\sig}{\Sigma}
\DeclareMathOperator{\conv}{conv}
\DeclareMathOperator{\cl}{cl}

\DeclareMathOperator{\interior}{int}
\DeclareMathOperator{\diff}{\backslash}
\DeclareMathOperator{\graph}{Graph}

\newcommand{\N}{\mathbb{N}}
\newcommand{\R}{\mathbb{R}}
\newcommand{\B}{\mathbb{B}}
\newcommand{\C}{\mathcal C}

\newcommand{\V}{\mathcal P}
\newcommand{\F}{\mathcal F}

\newtheorem{theorem}{Theorem}

\newtheorem{proposition}{Proposition}
\newtheorem{lemma}{Lemma}

\newtheorem{example}{Example}
\newproof{proof}{Proof}

\journal{Journal of Approximation Theory}

\begin{document}

\begin{frontmatter}

\title {On Optimality Conditions for Multivariate Chebyshev Relative Centers and Convex Analysis}

\author[1]{Alexandre Goldsztejn}
\ead{alexandre.goldsztejn@cnrs.fr}

\affiliation[1]{organization={Centre National de la Recherche Scientifique, Ecole Centrale de Nantes},
                city={Nantes},
                postcode={44000}, 
                country={France}}


\begin{abstract}
This paper investigates the characterization of Relative Chebyshev Centers for a uniformly bounded family of continuous functions. By interpreting this target family as a pointwise set-valued mapping, we show that taking the topological closure of its graph naturally avoids the completeness assumptions classically required in the literature by generating the corresponding semicontinuous envelopes. This multifunction perspective provides a direct geometric generalization of classical error signatures. Formulating the centering problem as an unconstrained, finite-dimensional non-smooth optimization problem, we derive explicit optimality and strong uniqueness conditions for generalized polynomials under arbitrary norms. These conditions naturally generalize the historical theorems of Kolmogorov, Cheney, Bartelt, and Smarzewski, while geometrically quantifying the strong uniqueness constant through inscribed dual balls.
\end{abstract}




\end{frontmatter}



\section{Introduction}\label{s:intro}

Uniform approximation has traditionally been formulated within the broad framework of functional analysis, specifically through the study of best approximations in Banach spaces~\cite{Braess1986}. While powerful in its ability to extend approximation theory to infinite-dimensional spaces, this abstract approach can obscure the fine geometric structure required to precisely characterize optimality in more specific contexts, such as the strong uniqueness of multivariate Relative Chebyshev Centers (RCC). Recent direct studies have sought to establish alternation theorems and strong uniqueness conditions for multivariate RCCs~\cite{Levis2023,Levis2024}. However, the absence of a unified geometric framework has led to relatively complex formulations, often requiring laborious technical adjustments to account for limiting cases, such as coincident extremal points~\cite{Levis2024}.

A central concept in this context is strong uniqueness, which guarantees that the approximation error grows at least linearly as one moves away from the optimal solution. Beyond its theoretical elegance, strong uniqueness has profound practical implications: it dictates the numerical stability and the fast local convergence of approximation algorithms~\cite{Kroo2010}. Furthermore, establishing \emph{quantitative} strong uniqueness---where the linear growth parameter $s$ is explicitly characterized---provides rigorous and computable guarantees on the optimization landscape.

To address these challenges, we reframe the Chebyshev approximation problem. Rather than treating it as a constrained minimization on the infinite-dimensional space $\C(X)$ over a subspace $\V$, we cast it as an unconstrained convex optimization problem natively defined on $\V$. This shift in perspective provides sharper geometric insight and allows us to bypass the standard completeness assumptions on the target set of functions~\cite{Levis2023,Levis2024}. By modeling incomplete families as \blue{interval-valued} multifunctions equipped with semicontinuous envelopes, the \emph{radius of the multifunction} emerges naturally as an intrinsic ``error floor''. Once this threshold is reached, optimality becomes geometrically trivial, cleanly explaining the phenomenon of coincident extremal points without resorting to ad-hoc technical proofs.

Moreover, \blue{interval-valued} functions enjoy a natural extension of error signatures. By analyzing the subdifferential of the uniform distance directly, we achieve a homogeneous and transparent formulation of optimality conditions. This geometric perspective highlights a deep connection with convex stationarity: Kolmogorov's criterion translates exactly to the non-negativity of directional derivatives, while Cheney's characterization and quantitative strong uniqueness are elegantly expressed through the inclusion of dual balls within the subdifferential.

Finally, we show that RCCs provide a natural framework for robust approximation where model uncertainties are treated as interval-valued functions. As illustrated by a geometric modeling problem in serial robotics in Section~\ref{s:robustRR}, this practical application confirms our theoretical insights, demonstrating how the intrinsic radius creates a numerical bottleneck that limits error reduction and ultimately destroys strong uniqueness when surplus degrees of freedom are introduced.

\section{Preliminaries}

\subsection{Relative Chebyshev Centers}

\subsubsection{Set-valued representation of Relative Chebyshev Centers}

The space of \blue{real-valued} continuous functions defined on the compact metric set $X$ is denoted by $\C(X)$ \blue{and endowed with the uniform norm $\|f\|_\infty=\max_{x\in X}|f(x)|$}.  We consider a $n$-dimensional linear subspace $\V\subseteq \C(X)$ and $n$ basis functions $\phi_i:X\rightarrow\R$ arranged as a vector-valued function $\phi:X\rightarrow\R^n$ defined by $\phi(x)=(\phi_1(x),\ldots,\phi_n(x))^{\top}$. Elements $p(x)=\phi(x)^{\top}a=a_1\,\phi_1(x)+\cdots+a_n\,\phi_n(x)$ of $\V$, where $a\in\R^n$ are the coordinates of $p$ in the basis, are called generalized polynomials.

Consider a nonempty uniformly bounded set of continuous functions $\F\subseteq \C(X)$. For convenience, given a generalized polynomial $p\in\V$ we call $\sup_{f\in \F} \, \|p-f\|_\infty$ the uniform Hausdorff distance between $\{p\}$ and $\F$, and denote it by $d_\infty(p,\F)$. The Chebyshev radius $r_\V(\F)$ of $\F$ relative to $\V$, or when there is no confusion regarding $\V$, the relative Chebyshev radius (RCR) of $\F$, is defined by
\begin{equation}
	r_\V(\F)=\inf_{p\in\V} \, d_\infty(p,\F).
\end{equation}
Relative Chebyshev centers (RCCs) of $\F$ are those generalized polynomials whose uniform Hausdorff distance to $\F$ is the RCR of $\F$.

To avoid the usual completeness assumption on $\F$, we characterize it geometrically through the closure of the union of its graphs in $X \times \R$:
\begin{equation}
	G=\cl\,\Bigl( \, \bigcup_{f\in\F}\graph(f) \, \Bigr).
\end{equation}
Since $X$ is a compact metric space and $\F$ is uniformly bounded, the closed set $G$ is compact in $X \times \R$. It will be convenient to interpret $G$ as a multifunction $F:X\rightrightarrows\R$ defined by $y\in F(x)\iff (x,y)\in G$. Note that $F(x)$ is also non-empty and compact, so we can now define the lower and upper envelopes of $F$ by
\begin{equation}\label{eq:fpm}
	f^-(x)=\min F(x) \text{ and } f^+(x)=\max F(x).
\end{equation}
Envelopes defined here, although similar in the intention, are actually different from the usual ones~\cite{Levis2023}, as illustrated by the following example.
\begin{example}
	Let $\F=\{x\mapsto 1-x^n:n\in\N^*\}$. Usual envelopes~\cite{Levis2023}, denoted here by $\fold^\pm(x)$, are defined pointwise by $\fold^-(x)=\inf_{f\in \F}f(x)$ and $\fold^+(x)=\sup_{f\in \F}f(x)$ leading here to $\fold^-(x)=1-x$ and $\fold^+(x)=1$ if $x\in[0,1)$ and $\fold^+(1)=0$. Now, the closure of the above union of graphs is the compact set
	\begin{equation}
		G=\{(x,y)\in \R^2:x\in[0,1],1-x \le y \le 1\},
	\end{equation}
	and corresponding envelopes are $f^-(x)=1-x$ and $f^+(x)=1$.
\end{example}
As $\F$ is not assumed to be complete~\cite[Definition 2.2]{Levis2023}, both the pointwise envelopes $\fold^\pm$ and the envelopes $f^\pm$ defined above may be discontinuous. However, the envelopes defined here are semicontinuous:
\begin{lemma}
	The envelopes $f^+$ and $f^-$ defined in~\eqref{eq:fpm} are respectively upper semicontinuous (u.s.c.) and lower semi-continuous (l.s.c.).
\end{lemma}
\begin{proof}
The envelope $f^+$ is u.s.c. if and only if its hypograph is closed in $X \times \mathbb{R}$. Its hypograph is simply the Minkowski sum $G + (\{0_X\} \times \mathbb{R}_{\le0})$. Since $G$ is compact and $\{0_X\} \times \mathbb{R}_{\le0}$ is closed, this sum is necessarily closed. A symmetric argument establishes the lower semicontinuity of $f^-$.
\end{proof}
The following example shows a discontinuous but u.s.c. upper envelope.
\begin{example}
	Let $\F=\{f_n \mid n \in \N^*\}$, where $f_n(x)$ is defined as the isosceles triangle of height $1$ on the interval $[\frac{1}{n+1}, \frac{1}{n}]$ and $0$ elsewhere. In particular, we have $f_n(0)=0$. For $x\in(0,1]$, the upper envelope $f^+$ is the concatenation of all triangles and is continuous. The closure of the union of all graphs contains the vertical segment $\{0\} \times [0,1]$, entailing $f^+(0)=1$ and making $f^+$ u.s.c.
\end{example}
The following \blue{proposition} shows that the closure operation has no impact on distances between continuous functions. We define
\begin{equation}
d_\infty(p,F)=\max_{x\in X}d_H\bigl(\,\{p(x)\},F(x)\,\bigr)=\max_{x\in X}\max\{p(x)-f^-(x),f^+(x)-p(x)\},
\end{equation}
where the maximum over the compact set $X$ is attained because $\max\{p(x)-f^-(x),f^+(x)-p(x)\}$ is the maximum of tw\blue{o u}.s.c. functions, and hence also u.s.c.

\begin{proposition}
	$d_\infty(p,\F)=d_\infty(p,F)$.
\end{proposition}
\begin{proof}
	Since $\bigcup_{f\in\F}\graph(f) \subseteq G$, we immediately have $d_\infty(p,\F) \leq d_\infty(p,F)$. For the reverse inequality, the continuity of $p$ and the compactness of $G$ ensure that $d_\infty(p,F)$ is attained at some $(x^*,y^*)\in G$, meaning $d_\infty(p,F)=\vert{}p(x^*)-y^*\vert{}$. Since $G$ is the closure of the union of the graphs of $\F$, there exist sequences $x_k\in X$ and $f_k\in \F$ such that $x_k \to x^*$ and $f_k(x_k) \to y^*$ as $k \to \infty$. By definition of the uniform distance, we have $\vert{}p(x_k) - f_k(x_k)\vert{} \leq d_\infty(p,\F)$ for all $k$. Taking the limit as $k \to \infty$, the continuity of $p$ yields $\vert{}p(x^*)-y^*\vert{} \leq d_\infty(p,\F)$.\qed
\end{proof}

The RCC problem is therefore cast into the more regular problem of computing the best uniform approximation of a multifunction $F:X\rightrightarrows \R$ possessing a compact graph, with an u.s.c. upper envelope $f^+$ and a l.s.c. lower envelope $f^-$:
\begin{equation}
	r_\V(\F)=\inf_{p\in\V} \, d_\infty(p,\F)=\inf_{p\in\V}\,d_\infty(p,F).
\end{equation}
The mapping $p \mapsto d_\infty(p, F)$ is continuous since it is $1$-Lipschitz (being the maximum of the $1$-Lipschitz functions $p\mapsto p(x)-f^-(x)$ and $p\mapsto f^+(x)-p(x)$). Furthermore, we note that $d_\infty(p,F)\geq\|p\|_\infty-\max_{x\in X}\max\{-f^-(x),f^+(x)\}$, making $p\mapsto d_\infty(p,F)$ coercive in $\V$. As a consequence, the infimum is attained for some minimizer $p\in\V$ and we can write $r_\V(\F)=\min_{p\in\V} \, d_\infty(p,\F)=\min_{p\in\V}\,d_\infty(p,F)$. Notably, this existence result holds without any completeness assumption on $\F$.

\subsubsection{Signatures of error multifunctions and coincident extrema}

The error multifunction $p-F$ is defined by $x\mapsto \{p(x)-y:y\in F(x)\}$. Extremal points of this error multifunction and the corresponding error signs are put together inside the signature
\begin{equation}
\sig(p-F)=\{(x,\sigma)\in X\times\{-1,1\}: \sigma \, d_\infty(p,F) \in p(x)-F(x)\}
\end{equation}
Signatures can be expressed explicitly using envelopes: being careful that envelopes of the error are $(p-F)^\pm=p-f^\mp$, define $e^+(p)=\max_{x\in X}p(x)-f^-(x)$, $e^-(p)=\max_{x\in X}f^+(x)-p(x)$, and $A^\pm(p)$ the corresponding extreme points, being all well defined because $p-f^-$ and $f^+-p$ are u.s.c. Then we have the following explicit expression for the signature:
\begin{equation}\label{eq:explicit-signature}
\sig(p-F)=\left\{\begin{array}{cl}
A^+(p)\times\{1\}&\text{if }e^-(p)<e^+(p)
\\A^-(p)\times\{-1\}&\text{if }e^-(p)>e^+(p)
\\(A^+(p)\times\{1\})\cup(A^(p)-\times\{-1\})&\text{otherwise.}
\end{array}\right.	
\end{equation}
By extension, we define $\sig(p-\F)=\sig(p-F)$.

Similarly to the best approximation of real-valued functions, the signature $\sig(p-F)$ plays a central role in the formulation of optimality conditions for the best approximation of the multifunction $F$. However, the latter has the specific property that a multifunction has a lower bound on the error of any uniform approximation: we define the radius $r_F$ of the multifunction $F$ by $r_F=\tfrac{1}{2}(f^+-f^-)$. Its maximum value, denoted by $\rF$ for convenience, is well defined because $f^+-f^-$ is non negative and u.s.c. on the compact $X$. Consequently, we have $d(p,F)\geq \rF$ for any $p\in \C(X)$, and $d(p,F)= \rF$ trivially implies $p$ is a best approximation. For such a best approximation $p$, it is clear that \blue{all points??} $x\in X$ such that $\tfrac{1}{2}(f^+(x)-f^-(x))=\rF$ appear twice in the error signature $\sig(p-F)$, with positive and negative error. Conversely, if $\{(x,r),(x,-r)\}\subseteq\sig(p-F)$ then $\rF\geq r=d(p,F)$ and therefore $p$ is a best approximation. In this situation, where the value of $p$ at one single point entails optimality, the multifunction $F$ has good chances to admit infinitely many best approximations. While this situation is atypical from the point of view of classical approximation, it is a fundamental feature of \blue{multifunctions}, and of relative Chebyshev centers.

To investigate how closely this minimal error is approached as the approximation degree increases, we consider a nested sequence of finite-dimensional subspaces $\V_n\subseteq\V_{n+1}$ whose union $\V_\infty = \bigcup_{n \in \mathbb{N}} \V_n$ is dense in $\C(X)$. We call the degree of $p\in\V_\infty$ the smallest $n$ such that $p\in\V_n$. We define the core $C_F$ of the multifunction $F$ to be the \blue{interval-valued} function
\begin{equation}
C_F(x)=[f^+(x)-\rF,f^-(x)+\rF],
\end{equation}
which has non-empty images since $f^+(x)-\rF\leq \tfrac{1}{2}\bigl(f^-(x)+f^+(x)\bigr) \leq f^-(x)+\rF$, with equality if and only if $r_F(x)=\rF$. The core function is useful because any continuous selection $f\in C_F$ satisfies $d_\infty(f,F)=\rF$. Since $f^+(x)-\rF$ and $f^-(x)+\rF$ are respectively u.s.c. and l.s.c., the Katětov–Tong insertion theorem shows that $C_F$ admits a continuous selection $\wf\in C_F$. Finally, the best uniform approximations $p_n\in\V_n$ of $\wf$ make $\dinf(p_n,F)\leq d(p_n,\wf)+\rF$ converge to $\rF$, entailing $\lim_{n\rightarrow \infty} E_\F(n)=\rF$ where $E_\F(n)$ is the error of best uniform approximation of the multifunction $F$, or equivalently, the Chebyshev radius of $\F$ relative to $\V_n$. With some additional hypothesis, the core actually admits a polynomial selection, i.e. $E_\F(n)=\rF$ for some $n\geq0$. The following lemma provides such a sufficient condition.

\begin{lemma}\label{lem:polynomial-selection}
	Assume that $\V_\infty$ is stable under multiplication. Let $G:X\rightrightarrows \R$ with $G(x)=[g^-(x),g^+(x)]$, $g^-$ u.s.c., $g^+$ l.s.c., $g^-(x)<g^+(x)$ inside $X\backslash \{x^*\}$ and $g^-(x^*)= g^+(x^*)$. Assume that there exist two generalized polynomials $p^\pm\in\V_\infty$ such that $p^-(x)<p^+(x)$ inside $X\diff\{x^*\}$, $p^\pm(x^*)=g^+(x^*)$, and $g^-(x)<p^-(x)<p^+(x)<g^+(x)$ inside $N\backslash \{x^*\}$ for a neighborhood $N$ of $x^*$. Then $g$ admits a generalized polynomial selection.
\end{lemma}
\begin{proof}
Without loss of generality, we can assume $N=B(x^*, \rho)$ and define $N'=B(x^*, \rho/2)$. We first build a continuous strict selection $s$ of $g$ that passes exactly through the center $c(x)=\frac{1}{2}(p^-(x)+p^+(x))$ of the funnel $[p^-(x),p^+(x)]$ inside $N'$. Since $g^-(x)<g^+(x)$ inside the compact set $X \setminus N'$, the Katětov–Tong insertion theorem guarantees the existence of a continuous strict selection $s_0(x)$, i.e., $g^-(x)<s_0(x)<g^+(x)$ inside $X \setminus N'$. 
Next, $X \setminus N$ and $\cl(N')$ are disjoint closed subsets of $X$ hence by Urysohn's lemma, there exists a continuous function $\phi: X \to [0,1]$ satisfying $\phi(x)=1$ on $X \setminus N$ and $\phi(x)=0$ on $\cl(N')$. We can now define the global continuous strict selection:
\begin{equation}
    s(x)=\phi(x)\,s_0(x)+(1-\phi(x))c(x).
\end{equation}

Now, we approximate $s$ by generalized polynomials $p(x)= c(x)+r(x)q(x)$ with
$r(x)=\frac{1}{2}(p^+(x)-p^-(x))$ and $q(x)$ a generalized polynomial to be determined. Such a $p(x)$ is indeed a generalized polynomial because $\V_\infty$ is assumed to be stable under multiplication. Note that the ratio $\frac{s(x)-c(x)}{r(x)}$, extended by $0$ at $x^*$, is continuous because $s(x)=c(x)$ inside the neighborhood $N'$ of $x^*$, so by density of $\V_\infty$ 
\begin{equation}\label{eq:lem:polynomial-selection}
	-\epsilon\leq q(x)-\frac{s(x)-c(x)}{r(x)}\leq\epsilon
\end{equation}
holds for an arbitrarily small $\epsilon>0$. Equivalently, $-r(x)\,\epsilon\leq p(x)-s(x)\leq r(x)\,\epsilon$. We consider first the case $x\in \cl(N')$ so $s(x)=c(x)$. In this case $\epsilon\leq 1$ entails
\begin{equation}
	p^-(x)\leq c(x)-\epsilon \,r(x)\leq r(x)\,q(x)+c(x)\leq c(x)+\epsilon\,r(x)\leq p^+(x).
\end{equation}
We now consider the case $x\in X\diff N'$ and define
\begin{equation}
\delta^-=\min_{x\in X\diff N'}s(x)-g^-(x) \ \text{ and } \ \delta^+=\min_{x\in X\diff N'}g^+(x)-s(x),
\end{equation}
both being positive because those difference functions are positive in the compact $X\diff N'$ and l.s.c. With $\delta=\min\{\delta^-,\delta^+\}$ we have that $-\delta\leq s(x)-p(x)\leq\delta$ implies $p(x)\in G(x)$ inside $X\diff N'$. Finally, choosing $\epsilon\leq \frac{\delta}{\|r\|_\infty}$ inside~\eqref{eq:lem:polynomial-selection} yields $-\delta\,\frac{r(x)}{\|r\|_\infty}\leq p(x)-s(x)\leq \delta\,\frac{r(x)}{\|r\|_\infty}$ and finally $-\delta\leq p(x)-s(x)\leq \delta$. We eventually proved that $p(x)\in G(x)$ inside $X$. \qed
\end{proof}

\begin{example}
    To illustrate the scope of Lemma~\ref{lem:polynomial-selection}, consider the disconnected compact set $X = [0,1] \cup \{2\}$ and the multifunction $F(x) = \sin(x) + [-x,x]$. 
    The radius is $r_F(x) = x$, which achieves its strict global maximum $\|r_F\|_\infty = 2$ solely at the isolated point $x^* = 2$. By definition of the core, we have $C_F(2) = \{\sin(2)\}$ and $C_F(x) = [\sin(x)+x-2, \sin(x)-x+2]$ for $x \in [0,1]$. 
    Since $x^*$ is an isolated point in $X$, the open neighborhood $N = \{2\}$ yields $N \setminus \{x^*\} = \emptyset$. The local funnel condition $g^-(x) < p^-(x) < p^+(x) < g^+(x)$ inside $N \setminus \{x^*\}$ is therefore vacuously true, and Lemma 1 trivially applies. 
    This geometrically highlights that any polynomial interpolating the point $(2, \sin(2))$ while strictly remaining within the loose bounds of $C_F(x)$ on $[0,1]$ is an optimal relative Chebyshev center.
\end{example}

Lemma~\ref{lem:polynomial-selection} also applies to RCCs whose radius $r_F$ admits a strict quadratic maximizer: that is, when $x^*$ is the unique maximizer of $r_F$, both $f^\pm$ are twice differentiable at $x^*$, and the Hessian $\nabla^2r_F(x^*)$ is symmetric negative definite (SND) when restricted to the contingent cone of $X$ at $x^*$. Under these conditions, a standard second-order Taylor expansion ensures the existence of the bounding polynomials $p^\pm$ required by Lemma~\ref{lem:polynomial-selection}. Furthermore, their quadratic terms can be explicitly constructed using the extremal eigenvalues of the Hessians $\nabla^2 f^\pm(x^*)$. A practical realization of this approach in robot kinematics is detailed in Section 4. Conversely, to illustrate a case that fails to admit a best polynomial approximation reaching the optimal radius $\rF$ (despite a large overall radius), consider $F(x)=[-\exp(-x^2),\exp(-x^2)]$ on $X=[-1,1]$. In this case, the core $C_F=[\exp(-x^2)-1,1-\exp(-x^2)]$ does not admit any polynomial selection.


\subsection{Convex analysis}

In this section, $\V$ is an $n$-dimensional real vector space, and $\{\phi_1,\ldots,\phi_n\}\subseteq\V$ is a basis. For clarity, the coordinate vector of $p\in\V$ is denoted by $[p]\in\R^n$, but we identify the dual element $g\in \V^*$ with its coordinate vector $(g(\phi_1), \dots, g(\phi_n))^{\top} \in \R^n$, so that $\dup{g}{p}=g^{\top}[p]$. The vector space $\V$ is endowed with a norm $\|\cdot\|$, the unit ball is denoted by $\B$, and the dual ball by $\B^*$. For example, if the norm is the maximum norm of the coefficient vector of $p$ in the basis, then the dual ball is the unit ball of the $1$-norm in the dual basis. For any $p \in \V \setminus \{0\}$, we denote by $p^\circ = p/\|p\|$ its normalized direction. 

For a convex function $m:\V\rightarrow\R$, a linear functional $g\in\V^*$ is a subgradient at $p\in \V$ if the affine function $q\mapsto m(p)+\dup{g}{q-p}$ remains less than or equal to $m(q)$ for all $q\in \V$. The subdifferential $\partial m(p)$ is the set of all subgradients at $p$, which is non-empty and compact since $\V$ is finite-dimensional and $m$ is continuous. A function is differentiable at $p$ if and only if its subdifferential contains a unique subgradient, which is also the gradient in this case. Here we use the standard formula for the subdifferential of a pointwise supremum convex function. Two classical proofs can be found in~\cite{jbhu2001} (based on directional derivatives) and~\cite{Nesterov2018} (based on epigraphs).

\begin{theorem}\label{thm:Bertsekas}
	Let $m_x:\V\rightarrow \R$ be convex functions indexed in the compact metric space $X$, and $m:\V\rightarrow\R$ be the pointwise supremum function $m(p)=\max_{x\in X} m_x(p)$. We assume that the mapping $x\mapsto m_x(p)$ is upper semi-continuous for each $p\in\V$. Then $m$ is convex and its subdifferential has the following expression:
	\begin{equation}
		\partial m(p)=\conv\bigcup\{\partial\, m_x(p):x\in \act(p)\},
	\end{equation}
	where the set of active indices is defined by $\act(p)=\{x\in X: m_x(p)=m(p)\}$.
\end{theorem}

The following theorem states optimality conditions for the unconstrained minimization of convex functions. Sharp minimizers were introduced by Polyak in the 1970s to analyze the convergence of minimization algorithms. In our context, they correspond to the notion of strongly unique best approximations. This specific statement, although known by experts, is usually scattered across various textbooks. A weaker form of the equivalence of the first three conditions can be found in~\cite[Lemma~3, page 137]{Polyak1987}. The fourth statement is a simple consequence of the third using Carathéodory's theorem. The more subtle fifth statement is a consequence of the third using the properties of positive spanning sets and positive bases established by Davis~\cite{Davis1954}. A concise proof is given in the appendix for completeness.

\begin{theorem}\label{thm:strong-uniqueness}
	Let $m:\V\rightarrow\R$ be a convex function. For a given $\bp\in\V$ and $s\geq0$, the following three conditions are equivalent:
	\begin{itemize}
		\item[(i)] $\forall q\in\V,\ m(q)\geq m(\bp)+s\,\|q-\bp\|$.
		\item[(ii)] $\forall q\in\V,\ m'(\bp,q)\geq s\,\|q\|$.
		\item[(iii)] $s\,\B^* \subseteq \partial m(\bp)$.
	\end{itemize}
	Suppose furthermore that $\partial m(\bp)=\conv E$. Then, the existence of $s\geq 0$ such that Condition (i) holds is equivalent to:
	\begin{itemize}
		\item[(iv)] $\exists \, g_1,\ldots,g_k\in E$ such that the $n\times k$ matrix whose columns are $g_i$ has a non-trivial kernel vector with non-negative components. Furthermore, $k\leq n+1$.
	\end{itemize}
	Finally, the existence of $s> 0$ such that Condition (i) holds is equivalent to:
	\begin{itemize}
		\item[(v)] $\exists \, g_1,\ldots,g_k\in E$ such that the $n\times k$ matrix whose columns are $g_i$ is full rank and has a kernel vector with strictly positive components. Furthermore, $n+1\leq k\leq 2n$.
	\end{itemize}
\end{theorem}
The directional derivative involved in Condition (ii) enjoys an expression based on the subdifferential:
\begin{equation}\label{eq:dirdevsub}
	m'(\bp,q)=\max\{\dup{g}{q}:g\in\partial m(\bp)\}.
\end{equation}



\section{Optimality conditions for RCCs}

For $p$ in the $n$-dimensional vector space $\V$ of generalized polynomials, we define the convex objective function
\begin{align}
m_\F(p)=d_\infty(p,\F)&=\max_{x\in X} \, \max \,\bigl\{ p(x)-f^-(x) ,\, f^+(x)-p(x) \bigr\} \notag \\
&=\max \,\bigl\{ e^+(p) ,\, e^-(p) \bigr\}.
\end{align}
This objective is the maximum of two pointwise supremum functions $e^\pm(p)$. For any fixed $x \in X$, the mappings $p\mapsto p(x)-f^-(x)$ and $p\mapsto f^+(x)-p(x)$ are affine (thus convex and continuous) on $\V$. For any fixed $p \in \V$, the mappings $x\mapsto p(x)-f^-(x)$ and $x\mapsto f^+(x)-p(x)$ are u.s.c. on the compact set $X$. Therefore, the subdifferential of $m_\F$ can be computed by a direct application of Theorem~\ref{thm:Bertsekas}.

\begin{lemma}
	\label{lem:subdifferential}
	$\partial m_\F(p)=\conv\{\sigma\,\delta_x\in\V^*:(x,\sigma)\in\sig(p-\F)\}$.
\end{lemma}
\begin{proof}
By Theorem~\ref{thm:Bertsekas}, $\partial m_\F(p)$ is the convex hull of the gradients of the active affine mappings with respect to $p$. Since $p\mapsto p(x)$ is the linear evaluation functional $\delta_x\in\V^*$, the gradients of $p\mapsto p(x)-f^-(x)$ and $p\mapsto f^+(x)-p(x)$ are exactly $\delta_x$ and $-\delta_x$. The supremum of these mappings over $X$ are $e^+(p)$ and $e^-(p)$, which are attained precisely on the sets $A^+(p)$ and $A^-(p)$. The overall active mappings dictating $m_\F(p)$ thus depend on the maximum between $e^+(p)$ and $e^-(p)$. If $e^-(p) < e^+(p)$, only the gradients $\delta_x$ for $x \in A^+(p)$ are active. If $e^-(p) > e^+(p)$, only $-\delta_x$ for $x \in A^-(p)$ are active. If $e^-(p) = e^+(p)$, both sets of gradients are active. This matches the explicit construction of $\sig(p-\F)$ in~\eqref{eq:explicit-signature}, concluding the proof. \qed
\end{proof}
The evaluation functional at $x$ has the following representation in the dual basis: $\delta_x=\sum_{i=1}^n\phi_i(x)\phi_i^*$. Accordingly, its coordinate vector is $\phi(x) = (\phi_1(x), \dots, \phi_n(x))^\top \in\R^n$, and the subdifferential can be represented with coordinates as
\begin{equation}\label{eq:subdifferential-coordinates}
\partial m_\F(p)=\conv\{\sigma\,\phi(x)\in\R^n:(x,\sigma)\in\sig(p-\F)\}.
\end{equation}
Let $\|\cdot\|$ be any norm on the space of generalized polynomials $\V$.

\begin{theorem}\label{thm:optimality-conditions}
Let $\F \subseteq C(X)$ be uniformly bounded, and $F\rightrightarrows \R$ be the associated closed multifunction. For given $\bp\in\V$ and $s\geq0$, the following three conditions are equivalent:
\begin{itemize}
	\item[(i)] $\forall q\in\V, \ \dinf(q,\F)\geq \dinf(\bp,\F)+s\,\|q-\bp\|$
	\item[(ii)] $\forall q\in\V \ , \ \max\bigl\{\sigma\,q(x):(x,\sigma)\in\sig(\bp-\F)\bigr\} \ \geq \ s\,\|q\|$
	\item[(iii)] $s\,\B^* \ \subseteq \ \conv\bigl\{\sigma\,\delta_x: (x,\sigma)\in\sig(\bp-\F)\bigr\}$.
\end{itemize}
Furthermore, the existence of $s\geq 0$ such that Condition (i) holds is equivalent to:
\begin{itemize}
	\item[(iv)] $\exists \,(x_1,\sigma_1),\ldots,(x_k,\sigma_k)\in\sig(\bp-\F)$ such that the $n\times k$ matrix whose columns are $\sigma_i\,\phi(x_i)$ has a non-trivial kernel vector with non-negative components. Furthermore $k\leq n+1$.
\end{itemize}
Finally, the existence of $s> 0$ such that Condition (i) holds is equivalent to:
\begin{itemize}
	\item[(v)] $\exists \,(x_1,\sigma_1),\ldots,(x_k,\sigma_k)\in\sig(\bp-\F)$ such that the $n\times k$ matrix whose columns are $\sigma_i\,\phi(x_i)$ is full rank and has a kernel vector with strictly positive components. Furthermore $n+1\leq k\leq 2n$.
\end{itemize}
\end{theorem}
\begin{proof}
The proof of Conditions (iii), (iv) and (v) is a direct application of optimality conditions of Theorem~\ref{thm:strong-uniqueness} using the subdifferential expression of Lemma~\ref{lem:subdifferential}, in its coordinate form~\eqref{eq:subdifferential-coordinates} for the last two conditions relying on the subgradient matrix kernel. For Condition (ii) we compute the directional derivative in Condition (ii) of Theorem~\ref{thm:strong-uniqueness} using the subdifferential formula~\eqref{eq:dirdevsub} and the subdifferential expression of Lemma~\ref{lem:subdifferential}:
\begin{align}
m_\F'(\bp,q)&=\max\{\dup{g}{q}:g\in\partial m_\F(\bp)\}
\\ &=\max\{\dup{g}{q}:g\in\conv \{\sigma\,\delta_x:(x,\sigma)\in\sig(\bp-\F)\}\}
\\ &=\max\{\sigma\,q(x):(x,\sigma)\in\sig(\bp-\F)\},
\end{align}
where the equality holds because the maximum of a linear functional over a convex set lies on one of its extreme points.
\qed
\end{proof}
\begin{figure}[t!]
\begin{center}
	\hspace{1.5cm}\includegraphics[width=0.25\linewidth]{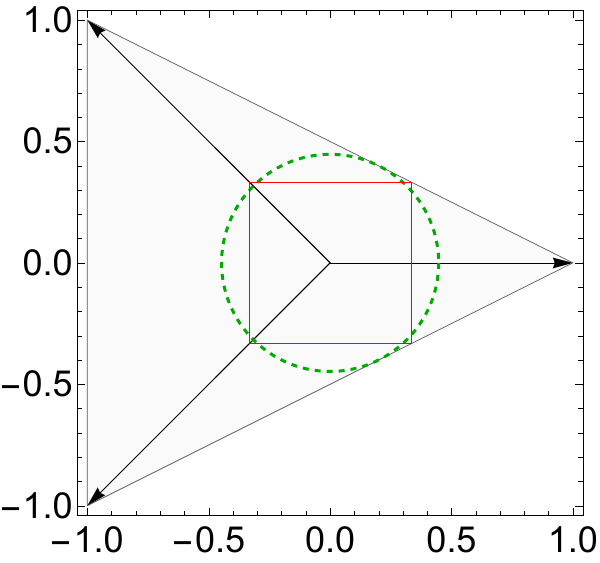}\hfill\includegraphics[width=0.45\linewidth]{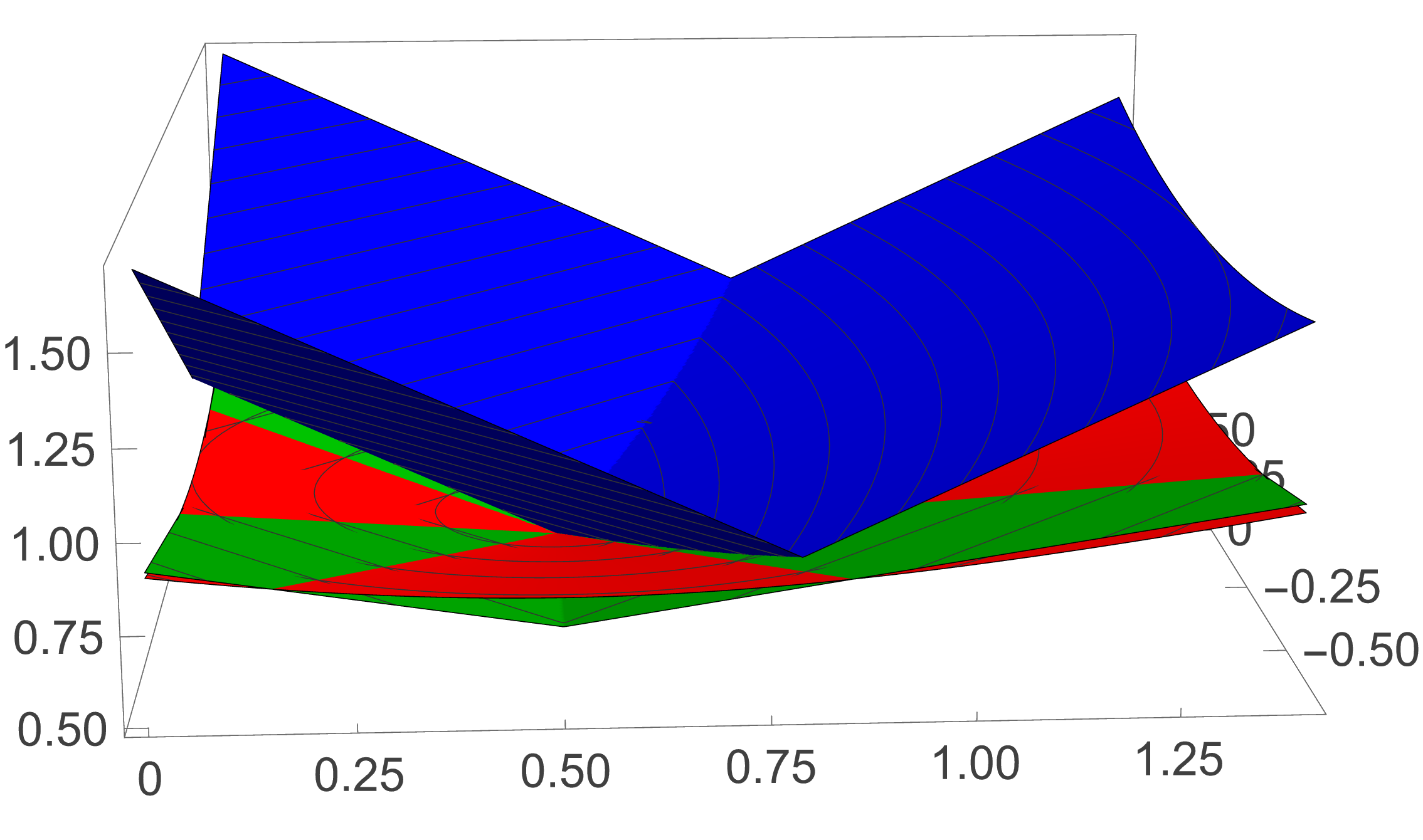}\hspace{1.5cm}~
\end{center}
	\caption{Left: the largest dual balls contained in the subdifferential of Example~\ref{ex:T2-sharp}. Right: in blue, the uniform error as a function of the coefficients $a_0$ and $a_1$, together with in red and green, the conic lower bounds corresponding to the dual balls.\label{fig:sharp-T2}}
\end{figure}
The following example illustrates the impact of different generalized polynomial norms on the optimality conditions.

\begin{example}\label{ex:T2-sharp}
	We consider the problem of uniformly approximating $f(x)=x^2$ (i.e., $\F=\{f\}$) by affine functions $p(x)=a_1+a_2 x$ on the interval $X=[-1,1]$. For the best uniform affine approximation $\bp(x)=\frac{1}{2}$, the signature is $\sig(\bp-\F)=\{(-1,\mathbf{-1}),(0,\mathbf{+1}),(1,\mathbf{-1})\}$. The corresponding subdifferential evaluated in coordinates is
	\begin{equation}
		\conv\left\{-\cv{1\\-1},\cv{1\\0},-\cv{1\\1}\right\},
	\end{equation}
	which is represented in the left plot of Figure~\ref{fig:sharp-T2}. 
	
	First, we consider the norm on $\V$ defined as the $2$-norm of the polynomial's coefficient vector, denoted by $\|[ \, \cdot \, ]\|_2$. Its dual norm is the Euclidean $2$-norm on the subgradient coordinate vectors. The largest dual ball included in the subdifferential in Condition (iii) has a radius of $s=\tfrac{1}{\sqrt{5}}$, and is represented as the dashed orange circle in the left plot of Figure~\ref{fig:sharp-T2}. For this dual ball, Condition (i) yields the following best conic lower bound:
	\begin{equation}
		\dinf(q,\F)\geq \dinf(\bp,\F)+\tfrac{1}{\sqrt{5}}\,\|[\,q-\bp\,]\|_2.
	\end{equation}
	Both $\dinf(q,\F)$ and its conic lower bound are represented in the right graphic of Figure~\ref{fig:sharp-T2}, in blue and red respectively.
	
	Next, we consider the uniform norm on $\V$, which corresponds exactly to the $1$-norm of the coefficient vector for affine functions on $X=[-1,1]$. Therefore, its dual norm is the supremum norm ($\infty$-norm) on the subgradient coordinate vectors. The largest dual ball (a square) inscribed in the subdifferential has a radius of $s=\tfrac{1}{3}$, and is represented as the green square in the left plot of Figure~\ref{fig:sharp-T2}. For this dual ball, Condition (i) yields the following best conic lower bound:
	\begin{equation}
		\dinf(q,\F)\geq \dinf(\bp,\F)+\tfrac{1}{3}\,\|\,q-\bp\,\|_\infty.
	\end{equation}
	This new conic lower bound is represented in the right graphic of Figure~\ref{fig:sharp-T2} in green.
\end{example}

Theorem~\ref{thm:optimality-conditions} generalizes the main optimality conditions for the approximation in a linear space:
\begin{itemize}
	\item For $s=0$, Condition (ii) is Kolmogorov's criterion for the approximation of real continuous functions, and for the uniform norm, this is Bartelt's generalized Kolmogorov's condition~\cite[Theorem 5]{Bartelt1973}. The general statement with an arbitrary norm and applicable to RCCs is new. From the proof of the theorem, we see that the quantity $\max\bigl\{\sigma\,q(x):(x,\sigma)\in\sig(\bp-\F)\bigr\}$ involved in Kolmogorov criterion is exactly the directional derivative of the convex function $p\mapsto d_\infty(p,\F)$ in the direction $q$.
	\item For $s=0$, Condition (iii) with coordinate form~\eqref{eq:subdifferential-coordinates} is Cheney's Characterization Theorem~\cite[page 73]{Cheney1982}. Condition (iii) of strong uniqueness for some $s>0$ is Bartelt's condition~\cite[Theorem 6]{Bartelt1973}. The general statement with $s>0$, an arbitrary norm and applicable to RCCs is new.
	\item Condition (v) of strong uniqueness generalizes Smarzewski~\cite[Corollary 2.2 page 218]{Smarzewski1990} to RCCs.
	\item Levis et al.'s annihilating measure condition~\cite[Theorem 4.5]{Levis2024} for relative Chebyshev centers is equivalent to matrix Condition (v) of Theorem~\ref{thm:optimality-conditions}, with the notable difference that our statement does not require $\F$ to be complete. Indeed, $\sum_{i=1}^k\,\lambda_i\,\sigma_i\,\phi(x_i)=0$ is equivalent to $\forall u\in\R^n,\bigl(\sum_{i=1}^k\,\lambda_i\,\sigma_i\,\phi(x_i)\bigr)^{\top}u=0$, which is seen to be the annihilating measure condition $\forall p\in P, \,\sigma_i\, p(x_i)=0$ by expanding the product by $u^\top$ and noticing that $\phi(x_i)^\top u_i=p(x_i)$. The full-rankness of the subgradient matrix is equivalent to the dimension condition \emph{(b3)} in~\cite[Theorem 4.5]{Levis2024}.
\end{itemize}


\section{Application to robust modeling of a planar serial robot}\label{s:robustRR}

\begin{figure}[t!]
\centering
\includegraphics[width=0.30\linewidth]{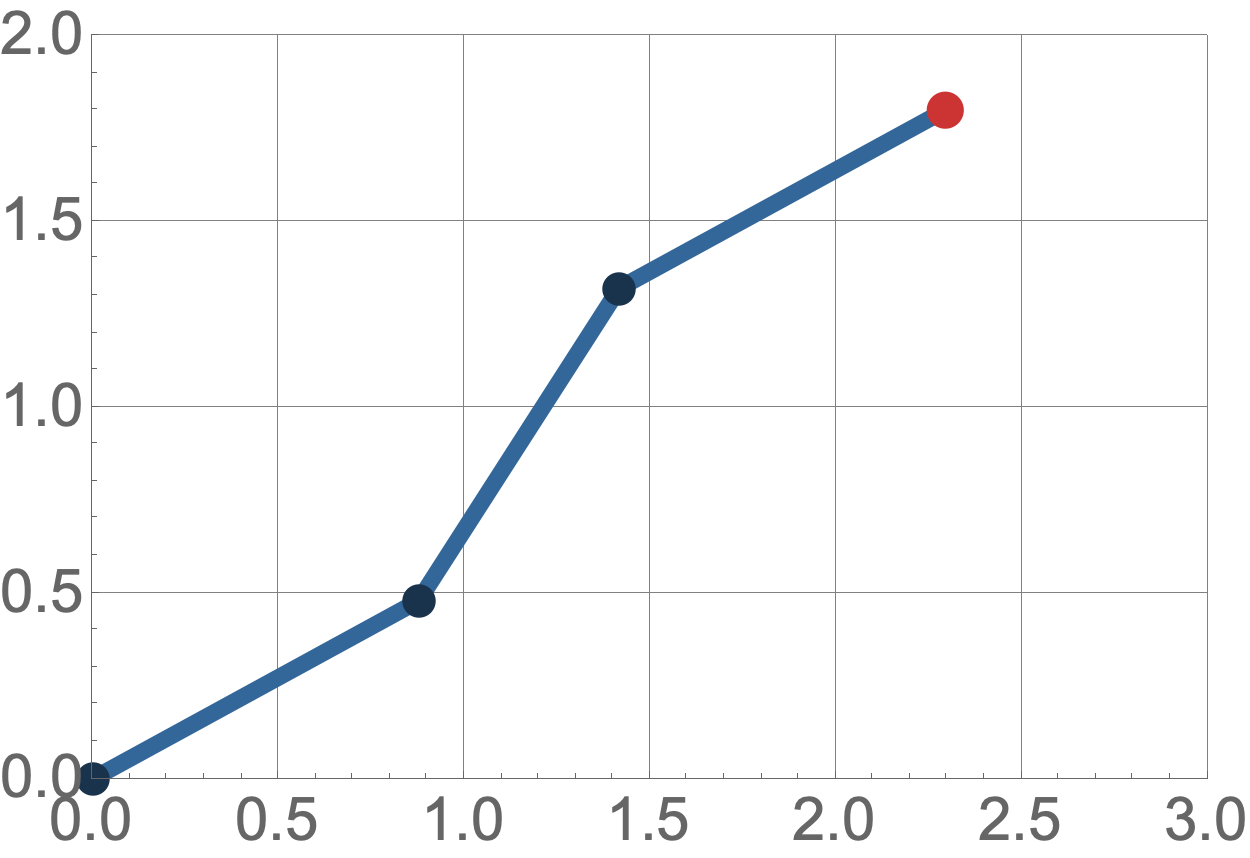}\hfill\includegraphics[width=0.34\linewidth]{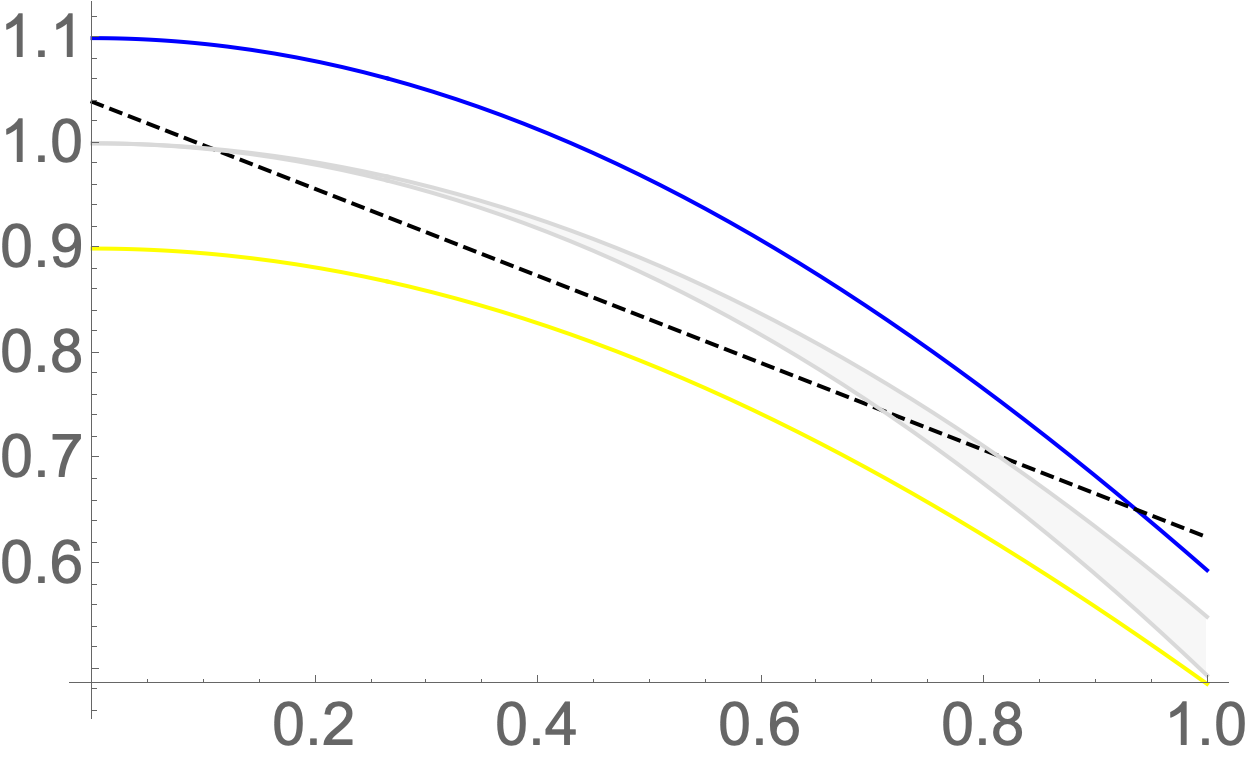}\includegraphics[width=0.35\linewidth]{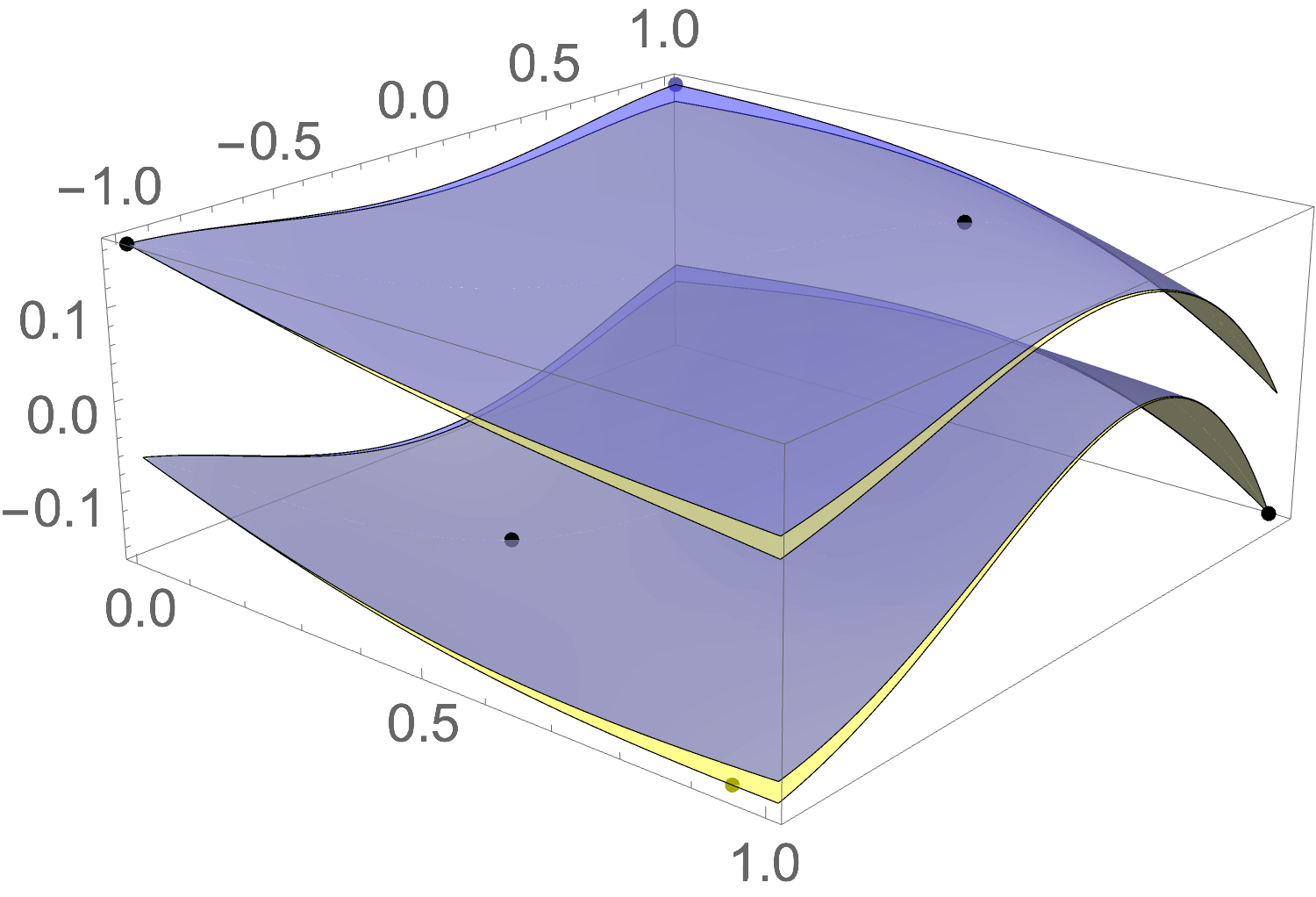}
\caption{\label{fig}Left: Representation of the redundant RRR robot. Middle: One link $x$ coordinate with the strongly unique affine (dashed black) and quadratic approximations (gray). Right: Lower and upper errors for the first (yellow) and second (blue) quadratic approximations of the two-link robot; black dots are common extremal points, the yellow (resp. first) point is the extremal point of the first (resp. second).}
\end{figure}

We consider a redundant planar serial robot with $m$ actuated joints whose angles are $\theta_i$, and link lengths $l_i=1+\delta_i$, with uncertainties satisfying $\delta\in\Delta\,\B_2$, where $\B_2$ is the Euclidean ball and $\Delta=0.1$. It is represented in Figure~\ref{fig} (left) for $m=3$. The end-effector coordinates are $x(\theta,\delta)=\sum_{i=1}^m(1+\delta_i)\cos(\beta_i)$ and $y=\sum_{i=1}^m(1+\delta_i)\sin(\beta_i)$, where $\beta_i=\sum_{j=1}^i\theta_j$. We approximate the first coordinate taking into account the uncertainties by defining $F:T\rightrightarrows\R$, with $F(\theta)=x(\theta,\Delta\B_2)$, and with $T=[0,\tfrac{\pi}{2}]\times[-\tfrac{\pi}{2},\tfrac{\pi}{2}]^{m-1}$ for breaking the central symmetry. Using the linearity of $x$ with respect to $\delta$, the envelopes are $f^\pm(\theta)=x(\theta,0)\pm\Delta\sqrt{\sum_{i=1}^m\cos^2(\beta_i)}$ and $\rF=\Delta\sqrt{m}$, the radius being attained at the unique maximizer $\theta^*=0$. Its Hessian matrix is easily verified to be symmetric negative definite in the auxiliary variables $\beta_i$, and Lemma~\ref{lem:polynomial-selection} applies here and shows that the limiting error $\rF$ is going to be attained by some polynomials. 

To compute the best approximation, we adapt Hettich’s Newton method~\cite{Hettich1976}. The optimality Condition~(4) or Condition~(5) is changed to a square system of equations by expressing the global extremality of extremal points using the local KKT necessary conditions. The Newton method is applied to this system of equations. It requires an initial estimate of the best approximation and of the corresponding extremal points, which is computed by solving a finite linear problem coming from a discretization of $X$. Such accurate double-precision initial estimates are provided in the accompanying Mathematica notebook, together with an implementation of the Newton iteration using high precision. All approximations presented below are rounded to four decimals, high accuracy coefficient being available in the notebook.

For $m=1$, the best affine approximation $1.0394 - 0.4137 \theta_1$ is computed successfully by the Newton iteration, and turns out to satisfy Condition~(5) and hence is strongly unique. It is represented in dashed black in Figure~\ref{fig} (center), where we can observe the error signature $\{(0., 0.1394), (0.3856, -0.1394), (1., 0.1394)\}$. The error of quadratic best approximations reaches $\rF$, and $\theta_1=0$ is a double extremal point. Discretizations and the Newton iteration fail at computing any approximation. However, numerical investigations lead us to conjecture that quadratic functions $1+a_2\theta_1^2$ for $a_2\in[1.1(\cos(1)-1),4.5]$ are all optimal quadratic approximations. They are represented in gray in Figure~\ref{fig} (center), where we see the uniform error coinciding with $\rF=0.1$ at $\theta_1=0$. 

For $m=2$, the Newton iteration converged to the best affine approximation $1.6994 - 0.7543\, \theta_1 - 0.3082\, \theta_2$, which is not strongly unique anymore, but is conjectured to be unique (proving uniqueness would involve investigating curvature information). Depending on the initial estimate, the Newton iteration converges to two best quadratic approximations: $1.9814 - 0.0549 \theta_1 - 0.7707\, \theta_1^2 - 0.0104\, \theta_2 - 0.7205\, \theta_1 \theta_2 - 0.3989\, \theta_2^2$ and $1.9866 - 0.0758 \theta_1 - 0.7498\, \theta_1^2 - 0.7413\, \theta_1 \theta_2 - 0.3936\, \theta_2^2$, whose errors are represented in Figure~\ref{fig} (right). Those two quadratic approximations share $4$ extremal points, and have one additional extremal point, conforming to~\cite[Lemma~1]{Roshchina2024}. The limiting radius $\rF$ is reached at degree $3$, where again the Newton method fail. 

For $m=3$, the Newton iteration converged to the best affine approximation $1.8765 - 0.8624\, \theta_1 - 0.4266\, \theta_2 - 0.1366\, \theta_3$, which is not strongly unique but also conjectured to be unique. Starting from degree $2$, the Newton iteration no longer converges properly. The usage of a pseudo-inverse makes the Newton iteration converge quadratically to two different solutions $2.7348 - 0.0892\,\theta_1 - 0.9698\,\theta_1^2 - 0.0215\,\theta_2 - 1.1374\,\theta_1\,\theta_2 - 0.5918\,\theta_2^2 - 0.01\,\theta_3 - 0.3884\,\theta_1\,\theta_3 - 0.4271\,\theta_2\,\theta_3 - 0.296\,\theta_3^2$ and $2.7345 - 0.0879\,\theta_1 - 0.9713\,\theta_1^2 - 0.0173\,\theta_2 - 1.1408\,\theta_1\,\theta_2 - 0.5583\,\theta_2^2 - 0.015\,\theta_3 - 0.3833\,\theta_1\,\theta_3 - 0.4948\,\theta_2\,\theta_3 - 0.2622\,\theta_3^2$, which have compatible local error bounds up to $10^{-100}$, but the system's singular Jacobian prevents any definite conclusion. The uniform error reaches the limit radius $\rF$ for degree $4$.

\section{Conclusion}

In this work, we reformulated the Relative Chebyshev Center problem through the lens of finite-dimensional convex analysis. By representing incomplete families of functions as compact multifunctions and studying their semicontinuous envelopes, we obtained a unified geometric framework. This approach naturally extends classical characterizations of best uniform approximations---such as Kolmogorov's and Cheney's criterion, and strong uniqueness---by relying directly on the subdifferential calculus of convex functions.

The application to robust robot kinematics illustrates the practical implications of this geometry. The intrinsic radius of the multifunction imposes a strict numerical bottleneck. Our experiments demonstrate that once an approximation reaches this error floor, additional degrees of freedom fail to reduce the uniform error further. Instead, they tend to destroy uniqueness, leading to singular Jacobians in numerical solvers.

While the present analysis relies on linear approximating subspaces, extending these optimality conditions to non-linear sets is a natural subsequent objective. For such non-convex approximations, non-smooth analysis tools, particularly Clarke's generalized gradients~\cite{Clarke1975, Li2003}, which enjoys a formula for pointwise supremum functions~\cite[Theorem 2.1 page 251]{Clarke1975} similar to Theorem~\ref{thm:Bertsekas}, offer a promising avenue to adapt the geometric framework developed here.

\section*{Acknowledgments}

This document is the results of the research grant AMEGO funded by Centre National de la Recherche Scientifique. During the preparation of this work, the author used Google Gemini to refine the presentation, improve readability, and explore relevant classical literature. After using this tool, the author rigorously verified all mathematical arguments, edited the content as needed, and takes full responsibility for the content of the published article.

\appendix

\section{Proof of Theorem~\ref{thm:strong-uniqueness}}

{$\boldsymbol{(i)\Rightarrow(ii)}$}: By definition of the directional derivative and using $(i)$ we have 
\begin{equation}
m'(\bp,q)=\lim_{t\rightarrow 0^+}\tfrac{1}{t}(m(\bp+tq)-m(\bp))\geq \tfrac{1}{t}(m(\bp)+s\|tq\|-m(\bp))=s\|q\|.
\end{equation}
{$\boldsymbol{\neg(ii)\Leftarrow\neg(iii)}$}: Let $\bg\in (s\B^{*})\diff\partial m(\bp)$. By the Separation Hyperplane Theorem, there exists $q\in P^{**}=P$ such that $\dup{q}{\bg}>\dup{q}{g}$ holds for all $g\in\partial m(\bp)$. Finally, $m'(\bp,q)=\max_{g\in\partial m(\bp)}\dup g q<\dup \bg q= \|q\|\dup{\bg}{q^\circ}\leq s\|q\|$, the last inequality holding because $\|\bg\|_*\leq s$ and $\|\tfrac{q}{\|q\|}\|=1$. {$\boldsymbol{(iii)\Rightarrow (i)}$}: By definition of subgradients, for all $g\in s\B^*$ we have $m(q)\geq m(p)+\dup{g}{q-p}=m(p)+\|q-p\|\dup{g}{(q-p)^\circ}$. Finally, $\max_{g\in s\B^*}\dup{g}{(q-p)^\circ}=s$. {$\boldsymbol{[\exists s\geq0 \, : (iii)]\Leftrightarrow (iv)}$}: By Carathéodory's theorem, $0\in\conv E$ if and only if $0\in\conv\{g_1,\ldots,g_k\}$ for some $g_i\in E$, with $k\leq n+1$. The matrix characterisation follows. {$\boldsymbol{[\exists s>0 \, : (iii)]\Leftrightarrow (v)}$}: Similarly, by Steinitz's theorem $0\in\interior(\conv E)$ if and only if $0\in\interior(\conv\{g_1,\ldots,g_k\})$ for some $g_i\in E$, with $k\leq 2n$. The matrix characterization follows from Stiemke's Theorem, relating the existence of a strictly positive vector in the kernel of $G$ to the origin being in the interior of the convex hull of its columns, provided $G$ has full rank.

%
%
%

\bibliographystyle{alpha}

\bibliography{SIREV_approximation}

@article{Li2003,
title = {On nonlinear simultaneous Chebyshev approximation problems},
journal = {Journal of Mathematical Analysis and Applications},
volume = {288},
number = {1},
pages = {167-181},
year = {2003},
issn = {0022-247X},
doi = {https://doi.org/10.1016/S0022-247X(03)00589-4},
author = {Chong Li and G.A. Watson}
}

@book{Braess1986,
  author    = {Braess, Dietrich},
  title     = {Nonlinear Approximation Theory},
  series    = {Springer Series in Computational Mathematics},
  volume    = {7},
  publisher = {Springer-Verlag},
  address   = {Berlin, Heidelberg},
  year      = {1986},
  doi       = {10.1007/978-3-642-61612-9},
  isbn      = {978-3-540-16279-7}
}

@article{Davis1954,
  title={Theory of positive linear dependence},
  author={Davis, Chandler},
  journal={American Journal of Mathematics},
  volume={76},
  number={4},
  pages={733--746},
  year={1954},
  publisher={Johns Hopkins University Press}
}

@book{Polyak1987,
author = {Polyak, Boris},
year = {1987},
publisher = {Optimization Software, Inc., Publications Division, New York},
title = {Introduction to Optimization}
}

@article{Smarzewski1990,
title = {Finite extremal characterization of strong uniqueness in normed spaces},
journal = {Journal of Approximation Theory},
volume = {62},
number = {2},
pages = {213-222},
year = {1990},
issn = {0021-9045},
doi = {https://doi.org/10.1016/0021-9045(90)90034-N},
author = {Ryszard Smarzewski}
}

@article{Kroo2010,
author = {Kro\'o, Andr\'as and Pinkus, Allan},
title = {Strong Uniqueness},
journal = {Surveys in Approximation Theory},
volume = {5},
pages = {1-91},
url = {https://www.emis.de/journals/SAT/papers/12/},
year = {2010}
}

@article{Levis2024,
title = {{Corrigendum to “Strong uniqueness and alternation theorems for relative Chebyshev centers” [J. Approx. Theory, 293 (2023) 105917]}},
journal = {Journal of Approximation Theory},
volume = {302},
pages = {106067},
year = {2024},
doi = {https://doi.org/10.1016/j.jat.2024.106067},
author = {F.E. Levis and C.V. Ridolfi and L. Zabala}
}

@article{Levis2023,
title = {Strong uniqueness and alternation theorems for relative Chebyshev centers},
journal = {Journal of Approximation Theory},
volume = {293},
pages = {105917},
year = {2023},
issn = {0021-9045},
doi = {https://doi.org/10.1016/j.jat.2023.105917},
url = {https://www.sciencedirect.com/science/article/pii/S0021904523000552},
author = {F.E. Levis and C.V. Ridolfi and L. Zabala},
}

@article{Roshchina2024,
	author = {Roshchina, Vera and Sukhorukova, Nadezda and Ugon, Julien},
	date = {2024/01/01},
	doi = {10.1007/s11590-023-02048-y},
	journal = {Optimization Letters},
	number = {1},
	pages = {33--55},
	title = {{Uniqueness of solutions in multivariate Chebyshev approximation problems}},
	url = {https://doi.org/10.1007/s11590-023-02048-y},
	volume = {18},
	year = {2024}
}

@InProceedings{Hettich1976,
author="Hettich, R.",
editor="Schaback, Robert and Scherer, Karl",
title="A newton-method for nonlinear Chebyshev approximation",
booktitle="Approximation Theory",
year="1976",
publisher="Springer",
address="Berlin, Heidelberg",
pages="222--236",
isbn="978-3-540-37552-4"
}

@article{Bartelt1973,
title = {Characterizations of strong unicity in approximation theory},
journal = {Journal of Approximation Theory},
volume = {9},
number = {3},
pages = {255-266},
year = {1973},
issn = {0021-9045},
author = {M.W Bartelt and H.W McLaughlin}
}

@article{Clarke1975,
  title={Generalized gradients and applications},
  author={Frank H. Clarke},
  journal={Transactions of the American Mathematical Society},
  year={1975},
  volume={205},
  pages={247-262}
}

@book{jbhu2001,
author = {Hiriart-Urruty, Jean-Baptiste and Lemaréchal, Claude},
year = {2001},
title = {Fundamentals of Convex Analysis},
publisher={Springer Berlin},
address={Heidelberg}
}

@book{Cheney1982,
  title={Introduction to Approximation Theory},
  author={E. W. Cheney},
  year={1982},
  publisher={AMS Chelsea Publishing},
  address={New York}
}

@book{Nesterov2018,
  title={Lectures on Convex Optimization},
  author={Nesterov, Yurii},
  year={2018},
  publisher={Springer},
  address={Cham}
}



\end{document}